\documentclass[10pt]{amsart}
\usepackage[T1]{fontenc}
\usepackage{lmodern,amssymb}
\usepackage[protrusion=true,expansion=false]{microtype}
\usepackage{xcolor}
\usepackage[hidelinks]{hyperref}
\newif\ifshowvalidation
\newif\ifvalidationinline

\newcommand{\ValidationMarkersMargin}{\showvalidationtrue\validationinlinefalse}

\ValidationMarkersMargin
\newcommand{\leanrepo}{https://github.com/janhubicka/lean-density-hales-jewett}
\newcommand{\leancommit}{a92888ae8260f9eb004ac906e9c399c422edbc72}
\newcommand{\ValidationLink}[5]{%
  \ifshowvalidation
    \ifvalidationinline
      \textcolor{#1}{\sffamily\scriptsize\href{#3}{#2: #4}}%
    \else
      \leavevmode\marginpar{\raggedright\href{#3}{\textcolor{#1}{\sffamily\bfseries\scriptsize #2}}}%
    \fi
  \fi}
\newcommand{\leanverifiedat}[3]{%
  \ValidationLink{green!45!black}{Lean\,\ensuremath{\checkmark}}{\leanrepo/blob/\leancommit/#1\#L#2}{#3}{}}%
\newif\ifproofoverview
\proofoverviewfalse
\newcommand{\dens}{\operatorname{dens}}
\newcommand{\conc}{\mkern1mu{}^{\smallfrown}\mkern1mu}
\newtheorem{theorem}{Theorem}[section]
\newtheorem{lemma}[theorem]{Lemma}
\newtheorem{observation}[theorem]{Observation}
\theoremstyle{definition}
\newtheorem{definition}[theorem]{Definition}

\title[A proof of density Hales--Jewett]{A proof of the density Hales--Jewett theorem}
\author{Jan Hubi\v cka}
\address[J.H.]{Charles University, Faculty of Mathematics and Physics,
Department of Applied Mathematics (KAM), Prague, Czech Republic}
\email{hubicka@kam.mff.cuni.cz}
\author{Mat\v ej Kone\v cn\'y}
\address[M.K.]{Charles University, Faculty of Mathematics and Physics,
Department of Applied Mathematics (KAM), Prague, Czech Republic}
\email{matej@kam.mff.cuni.cz}
\author{Stevo Todor\v{c}evi\'{c}}
\address[S.T.]{Department of Mathematics,
University of Toronto, Canada; Institut de Math\'ematiques de Jussieu,
CNRS, Paris, France; and Matemati\v{c}ki institut, SANU, Belgrade, Serbia}
\email{stevo@math.toronto.edu}
\thanks{J.H. and M.K. were supported by project 25-15571S of the Czech Science
Foundation (GA\v CR) and by a project that has received funding from the
European Research Council (ERC) under the European Union's Horizon 2020
research and innovation programme (grant agreement no.~810115, DYNASNET).
S.T. acknowledges support from NSERC grant (RGPIN-2025-04386).}
\hypersetup{pdftitle={A proof of the density Hales--Jewett theorem}}
\begin{document}
\begin{abstract}
We give a fully self-contained combinatorial proof of the density Hales--Jewett
theorem by induction on the alphabet size, packing subspaces in individual
sections of insensitive sets and using double counting of substitutions.
\end{abstract}
\maketitle

\section{Introduction}

All alphabets are finite and nonempty. Words of length $n$ are indexed
by $0,\ldots,n-1$, and variable symbols are fixed outside the alphabets
under consideration. Let $\Sigma$ be an alphabet and $\lambda$ a variable.
Let $L\in(\Sigma\cup\{\lambda\})^n$ be a \emph{variable word}, that is,
$\lambda$ occurs at least once in $L$. For $a\in\Sigma$, write $L(a)$ for
the word obtained by replacing each $\lambda$ by $a$. The \emph{combinatorial
line} represented by $L$ is the set $\{L(a):a\in\Sigma\}$. A set
$A\subseteq\Sigma^n$ contains this line if $L(a)\in A$ for every $a\in\Sigma$.

In this paper we give a short proof of the following
well-known theorem.

\begin{theorem}[Furstenberg--Katznelson~\cite{FK}]\label{thm:dhj}
\leanverifiedat{DensityHalesJewett/Corollaries.lean}{65}{density Hales--Jewett in cardinality form}
For every finite nonempty alphabet $\Sigma$ and every $\delta>0$ there is
a positive integer $N$ such that, for every integer $n\ge N$, every
set $A\subseteq\Sigma^n$
with $|A|\ge\delta|\Sigma|^n$ contains a combinatorial line.
\end{theorem}

\section{Preliminaries}

For an alphabet $\Sigma$, $n\ge1$ and $A\subseteq\Sigma^n$, write
$\dens(A)=|A|/|\Sigma|^n$. For nonempty $S\subseteq\Sigma^n$ put
$\dens_S(A)=|A\cap S|/|S|$. Call $A$ \emph{line-free} if it contains no line.
Let $\mathcal L_\Sigma(n)$ be the set of variable words of length $n$
over $\Sigma$; for $L\in\mathcal L_\Sigma(n)$ and $S\subseteq\Sigma$, put
$L[S]=\{L(a):a\in S\}$. Write $u\conc v$ for concatenation. A
\emph{block} of a word is its restriction to a consecutive interval of
coordinates, read in order.

For $i,j\ge0$, $m\ge1$ and $A\subseteq\Sigma^{i+m+j}$, the \emph{section}
of $A$ at a fixed prefix $u\in\Sigma^i$ and suffix $v\in\Sigma^j$ is
$\{w\in\Sigma^m:u\conc w\conc v\in A\}$. We write $\Sigma^0$ for the
singleton consisting of the empty word and $A_u$ for the section with prefix
$u$ and empty suffix.

For $k\ge1$, a \emph{$k$-variable word} $W$ over $\Sigma$ is a word over
$\Sigma\cup\{\lambda_0,\dots,\lambda_{k-1}\}$ in which each of the $k$
distinct variables occurs at least once.
For $w\in\Sigma^k$, let $W(w)$ denote simultaneous substitution of
$w_i$ for $\lambda_i$. If $W$ has length $n$, the set
$W[\Sigma^k]=\{W(w):w\in\Sigma^k\}$ is a \emph{$k$-dimensional
combinatorial subspace} (or \emph{subspace}) of $\Sigma^n$.
We impose no order on occurrences of distinct variables.
One-dimensional subspaces are precisely the combinatorial lines.
\leanverifiedat{DensityHalesJewett/Geometry.lean}{77}{injectivity of substitution}
The map $w\mapsto W(w)$ is a bijection from $\Sigma^k$ onto $W[\Sigma^k]$ and,
by composition of variable words, maps $\ell$-dimensional subspaces of
$\Sigma^k$ to $\ell$-dimensional subspaces of $\Sigma^n$, for every
positive integer $\ell$.

For positive integers $k,n$, let $\delta_{\Sigma,k}(n)$ denote the maximum
density of a subset of $\Sigma^n$ containing no $k$-dimensional
combinatorial subspace, and put $\delta_\Sigma(n)=\delta_{\Sigma,1}(n)$.
Fixing the first coordinate preserves the absence of $k$-dimensional
subspaces. Averaging over its values gives
$\delta_{\Sigma,k}(n+1)\le \delta_{\Sigma,k}(n)$; hence $\delta_{\Sigma,k}(n)$ converges as $n\to\infty$.

For every finite nonempty index set $I$ and family $(P_i)_{i\in I}$
of subsets of $\Sigma^m$ with $m\ge1$ (allowing repetitions), we have
\leanverifiedat{DensityHalesJewett/Sections.lean}{127}{averaging the line-deletion bound}
\begin{equation}\label{eq:lines}
 \sum_{i\in I}\dens(P_i)\le |I|\delta_\Sigma(m)+
 \frac{1}{|\Sigma|^m}\sum_{L\in\mathcal L_\Sigma(m)}
 |\{i\in I:L[\Sigma]\subseteq P_i\}|.
\end{equation}
Indeed, for each $P_i$ choose one point of every contained line and delete
all the chosen points. The remaining set is line-free, so its density is at
most $\delta_\Sigma(m)$. The number of deleted words is at most the number
of contained lines.
\begin{observation}[From lines to subspaces]\label{obs:multi}
\leanverifiedat{DensityHalesJewett/Completion.lean}{43}{multidimensional induction}
If $\delta_\Sigma(n)\to0$ as $n\to\infty$, then $\delta_{\Sigma,k}(n)\to0$
for every positive integer $k$.
\end{observation}
\begin{proof}
Induct on $k$, the case $k=1$ being the hypothesis.
For $m,n\ge1$, suppose $A\subseteq\Sigma^{m+n}$ contains no $(k+1)$-dimensional
subspace, and for every $y\in\Sigma^n$ put
$P_y=\{x\in\Sigma^m:x\conc y\in A\}$.
For each $L\in\mathcal L_\Sigma(m)$ the set of $y$ with
$L[\Sigma]\subseteq P_y$ contains no $k$-dimensional subspace, since
concatenating $L$ with a variable word defining such a subspace, using
disjoint variables, would give a $(k+1)$-dimensional subspace in $A$.
By~\eqref{eq:lines},
\[
 \dens(A)=\frac{1}{|\Sigma|^n}\sum_{y\in\Sigma^n}\dens(P_y)
 \le \delta_\Sigma(m)+
 \frac{|\mathcal L_\Sigma(m)|}{|\Sigma|^m}\,\delta_{\Sigma,k}(n).
\]
By induction, for each fixed $m$ the second summand tends to zero as
$n\to\infty$. Since the bound holds for every $A$ and every $m$, and
$\delta_\Sigma(m)\to0$, the assertion follows.
\end{proof}


The following observation supplies the family of line-free sets used in
Section~\ref{sec:missing}.

\begin{observation}[Nearly uniform sections]\label{obs:uniform}
\leanverifiedat{DensityHalesJewett/Extremal.lean}{134}{nearly uniform extremal sections}
Fix an alphabet $\Sigma$ and put $\rho=\inf_{n\ge1}\delta_\Sigma(n)$. For every
$m\ge1$ and $\varepsilon>0$ there is a positive integer $n$ and a family
$(B_y)_{y\in\Sigma^n}$ of line-free subsets of $\Sigma^m$ such that every
$w\in\Sigma^m$ belongs to at least $(\rho-\varepsilon)|\Sigma|^n$ of the sets
$B_y$ (counted by their indices).
\end{observation}
\begin{proof}
Choose $n\ge1$ with $\delta_\Sigma(n)\le\rho+\varepsilon/|\Sigma|^m$ and a line-free set
$A\subseteq\Sigma^{m+n}$ of density $\delta_\Sigma(m+n)$. For each $y\in\Sigma^n$,
let $B_y=\{w\in\Sigma^m:w\conc y\in A\}$ be the section at suffix $y$.
Each $B_y$ is line-free.
For $w\in\Sigma^m$, put $\rho_w=\dens(A_w)$.
Each section $A_w$ is line-free, so $\rho_w\le \delta_\Sigma(n)$. Counting $A$ by its
sections gives $\sum_{v\in\Sigma^m}\rho_v=|\Sigma|^m \delta_\Sigma(m+n)$. Consequently,
for every $w\in\Sigma^m$,
\[
 \delta_\Sigma(n)-\rho_w\le\sum_{v\in\Sigma^m}\bigl(\delta_\Sigma(n)-\rho_v\bigr)
 \le |\Sigma|^m\bigl(\delta_\Sigma(n)-\rho\bigr)\le\varepsilon.
\]
Thus $|\{y:w\in B_y\}|=\rho_w|\Sigma|^n\ge(\rho-\varepsilon)|\Sigma|^n$.
\end{proof}

\section{Tiling by subspaces}\label{sec:tiling}

Throughout this section, let $\Pi=\Sigma\cup\{\alpha\}$ with
$\alpha\notin\Sigma$ and $\Sigma\ne\varnothing$, and assume $\delta_\Sigma(n)\to0$.
For $a\in\Pi$ and $n\ge1$, define $\varphi_a:\Pi^n\to\Pi^n$ by letting
$\varphi_a(w)$ be the word obtained from $w$ by replacing every occurrence
of $\alpha$ by $a$.

\begin{definition}[Insensitivity]\label{def:insensitive}
For $n\ge1$ and $a\in\Sigma$, a set $D\subseteq\Pi^n$ is
\emph{$a$-insensitive} if for all $x,y\in\Pi^n$ with
$\varphi_a(x)=\varphi_a(y)$, we have $x\in D$ if and only if
$y\in D$.
\end{definition}

For $a\in\Sigma$, if $D\subseteq\Pi^n$ is $a$-insensitive, so are
$\Pi^n\setminus D$ and $\{w\in\Pi^k:W(w)\in D\}$ for every $k$-variable
word $W$ over $\Pi$ of length $n$, since for $x,y\in\Pi^k$ with
$\varphi_a(x)=\varphi_a(y)$ we have
$\varphi_a(W(x))=\varphi_a(W(y))$.

\begin{definition}[Tiling]\label{def:tiling}
A \emph{tiling} of $D\subseteq\Pi^n$ is a possibly empty family
$\mathcal S$ of pairwise disjoint subspaces of $\Pi^n$ contained in $D$.
Its \emph{error} is
$\dens(D\setminus\bigcup\mathcal S)$. It \emph{respects} a set if
each of its subspaces is contained in or disjoint from that set.
\end{definition}

\begin{lemma}[Tiling one insensitive set]\label{lem:tiling}
\leanverifiedat{DensityHalesJewett/BlockBounds.lean}{58}{disjoint subspaces in an insensitive set}
For every positive integer $k$ and every $\varepsilon>0$ there is a positive
integer $N$ such that, for every $a\in\Sigma$ and every $n\ge N$, every
$a$-insensitive set $D\subseteq\Pi^n$ admits a tiling by $k$-dimensional
subspaces with error at most $\varepsilon$.
\end{lemma}
\begin{proof}
By Observation~\ref{obs:multi}, choose $m\ge1$ with
$\eta=\delta_{\Sigma,k}(m)\le\varepsilon/2$ and put $\theta=(|\Sigma|/|\Pi|)^m$.
Choose $\ell\ge1$ with $(1-\theta)^\ell\le\varepsilon/2$ and put $N=\ell m$.
Fix $a\in\Sigma$, $n\ge N$ and an $a$-insensitive set $D\subseteq\Pi^n$.
Divide the first $\ell m$ coordinates into $\ell$ consecutive blocks of length $m$.
For $0\le j\le \ell$, let $E_j$ consist of the words in $\Pi^n$ having a block
in $\Sigma^m$ among their first $j$ blocks.

We construct by induction $D=D_0\supseteq\cdots\supseteq D_\ell$ and
$\varnothing=\mathcal S_0\subseteq\cdots\subseteq\mathcal S_\ell$ such that,
for every $0\le j\le \ell$,
\begin{enumerate}
\item[(i)] $\mathcal S_j$ is a tiling of $D$ by $k$-dimensional
subspaces and $D_j=D\setminus\bigcup\mathcal S_j$;
\item[(ii)] if $j<\ell$, the section $(D_j)_u$ is $a$-insensitive for every
$u\in\Pi^{jm}$;
\item[(iii)] $|D_j\cap E_j|\le\eta|E_j|$.
\end{enumerate}
For $j=0$ these conditions hold since $D$ is $a$-insensitive and $E_0=\varnothing$.

At step $j\ge1$, for each prefix $u\in\Pi^{(j-1)m}$ whose $j-1$
blocks all lie outside $\Sigma^m$ and suffix $v\in\Pi^{n-jm}$, let
$R=\{w\in\Pi^m:u\conc w\conc v\in D_{j-1}\}$.
By (ii) for $j-1$, $R$ is $a$-insensitive.

\leanverifiedat{DensityHalesJewett/Construction.lean}{74}{one-block packing}
For each possible $R$, fix a maximal family of pairwise disjoint
$k$-dimensional subspaces contained in $R\cap\Sigma^m$, and choose for each
of them a defining $k$-variable word $W$ over $\Sigma$. Replace, for each
such $W$, $W[\Sigma^k]$ by $W[\Pi^k]$.
As the constants of $W$ belong to $\Sigma$, for $w\in\Pi^k$ we have
$\varphi_a(W(w))=W(\varphi_a(w))\in W[\Sigma^k]$.
Thus the enlarged subspaces are disjoint and, by insensitivity,
contained in $R$.
With prefix $u$ and suffix $v$ fixed, they give tiles in $D_{j-1}$.
Add all these tiles to $\mathcal S_{j-1}$ to obtain $\mathcal S_j$
and define $D_j$ by (i). Different pairs $u,v$ give disjoint sections,
so (i) holds.

For $j<\ell$, if $\varphi_a(v)=\varphi_a(v')$, (ii) for $j-1$ gives equal
sections $R$, so the same subspaces of $\Pi^m$ are removed in both.
No tiles are added for other prefixes $u$, proving (ii).

\leanverifiedat{DensityHalesJewett/Construction.lean}{261}{packing successive blocks}
By maximality and the choice of $m$, for each pair $u,v$ considered,
at most $\eta|\Sigma|^m$ words $u\conc w\conc v$, $w\in\Sigma^m$,
belong to $D_j$. These groups of words partition $E_j\setminus E_{j-1}$,
so $|D_j\cap E_j|\le |D_{j-1}\cap E_{j-1}|+
\eta|E_j\setminus E_{j-1}|\le\eta|E_j|$, proving (iii).

By (iii) and $|\Pi^n\setminus E_\ell|=(1-\theta)^\ell|\Pi|^n$,
$\mathcal S_\ell$ has error at most $\eta+(1-\theta)^\ell\le\varepsilon$.
\end{proof}

\begin{samepage}
\begin{lemma}[Simultaneous tiling]\label{lem:partition}
\leanverifiedat{DensityHalesJewett/PartitionConstruction.lean}{191}{simultaneous disjoint subspaces for a list of letters}
For every nonempty $J\subseteq\Sigma$, positive integer $k$ and
$\varepsilon>0$ there is a positive integer $N$ such that, for every
$n\ge N$ and every family $(D_a)_{a\in J}$ of subsets of $\Pi^n$
such that $D_a$ is $a$-insensitive for every $a\in J$, there exists
a tiling of $\Pi^n$ by $k$-dimensional subspaces with error at most
$\varepsilon$ respecting every $D_a$, $a\in J$.
\end{lemma}
\begin{proof}
Induct on $|J|$. For one set, apply Lemma~\ref{lem:tiling} to the set and
its complement with $\varepsilon/2$ each. For $|J|>1$, fix $b\in J$
and choose $\ell$ sufficiently large by the one-set case with dimension $k$ and error
$\varepsilon/2$. Choose $N$ by induction for $J\setminus\{b\}$,
dimension $\ell$ and error $\varepsilon/2$. Identifying each resulting
subspace with $\Pi^\ell$ via its variable word, the restriction of $D_b$
to it is $b$-insensitive. The one-set case
gives a tiling of each such subspace $S$ respecting $D_b$, with
uncovered relative density in $S$ at most $\varepsilon/2$.
By composition, these $k$-dimensional subspaces give the desired tiling,
with total error at most $\varepsilon/2+\varepsilon/2$.
\end{proof}
\end{samepage}

\section{Lines missing one point}\label{sec:missing}

Recall that $\Pi=\Sigma\cup\{\alpha\}$, where $\alpha\notin\Sigma$.
Continue to assume $\delta_\Sigma(n)\to0$. Put $\rho=\inf_{n\ge1}\delta_\Pi(n)$
and suppose $\rho>0$.

\begin{definition}[Missing point]\label{def:missing-point}
Given a positive integer $n$, a line-free set $A\subseteq\Pi^n$ and
$L\in\mathcal L_\Pi(n)$, we call $L(\alpha)$ the \emph{missing point} of $L$ with respect to $A$
if $L(a)\in A$ for every $a\in\Sigma$ and $L(\alpha)\notin A$.
\end{definition}

The following lemma will be used to bound the frequency of missing points.

\begin{lemma}[Missing-point bound]\label{lem:missing}
\leanverifiedat{DensityHalesJewett/RandomBlocks.lean}{102}{missing-line estimate}
For every $\varepsilon>0$ there is a positive integer $N$ such that,
for every integer $m\ge N$, every family $(D_a)_{a\in\Sigma}$ of subsets
of $\Pi^m$ with $D_a$ being $a$-insensitive for every $a\in\Sigma$,
and every line-free set $C\subseteq\Pi^m$ disjoint from
$M=\bigcap_{a\in\Sigma}D_a$, we have
\[
 \dens(C)+\rho\dens(M)\le\rho+2\varepsilon.
\]
\end{lemma}
\begin{proof}
Choose $k\ge1$ with $\delta_\Pi(k)\le\rho+\varepsilon$. By
Lemma~\ref{lem:partition}, for sufficiently large $m$ there is a tiling
of $\Pi^m$ respecting every $D_a$ by $k$-dimensional subspaces,
with error at most $\varepsilon$.
Tiles contained in $M$ contain no point of $C$. On each other tile,
the pullback of $C$ to $\Pi^k$ is line-free and has density at most
$\rho+\varepsilon$.
The total size of these other tiles is at most $|\Pi^m\setminus M|$.
Thus $\dens(C)\le(\rho+\varepsilon)(1-\dens(M))+\varepsilon$,
which implies the assertion.
\end{proof}

\begin{samepage}
For positive integers $k,m$ and a tuple
$X=(x_0,\ldots,x_{k-1})\in(\Pi^m)^k$, call the words $x_i$ the
\emph{blocks} of $X$. For each $0\le i<k$, let $x'_i$ be the word
obtained from $x_i$ by replacing every occurrence of $\alpha$ by $\lambda_i$.
Let $W_X=\lambda_0\dots\lambda_{k-1}\conc x'_0\conc\cdots\conc x'_{k-1}$.
This is a $k$-variable word of length $k(m+1)$.
\leanverifiedat{DensityHalesJewett/RandomBlocks.lean}{68}{substitution as a variable word}
Using the substitution maps $\varphi_a$ from Section~\ref{sec:tiling}, which replace
$\alpha$ by $a$, we have that for every $w=(w_0,\ldots,w_{k-1})\in\Pi^k$,
\[
 W_X(w)=w\conc\varphi_{w_0}(x_0)\conc\cdots\conc\varphi_{w_{k-1}}(x_{k-1}).
\]
\end{samepage}

\begin{lemma}[Substitution family]\label{lem:substitution}
\leanverifiedat{DensityHalesJewett/Main.lean}{62}{family with word and line multiplicity bounds}
For every positive integer $k$ and every $\varepsilon>0$ there is a
finite nonempty index set $I$ and a family $(P_i)_{i\in I}$ of subsets of
$\Sigma^k$ such that every word of $\Sigma^k$ belongs to at least
$(\rho-\varepsilon)|I|$ of the sets and every combinatorial line in $\Sigma^k$
is contained in at most $\varepsilon|I|$ of them (counted by their indices).
\end{lemma}
\begin{proof}
Put $\delta=\rho\varepsilon/3$ and take $m$ sufficiently large for
Lemma~\ref{lem:missing} with error parameter $\delta$.
By Observation~\ref{obs:uniform}, take a family
$(B_y)_{y\in\Pi^n}$ of line-free subsets of $\Pi^{k(m+1)}$ in which
each word belongs to at least $(\rho-\delta)|\Pi|^n$ of the sets.
Put $I=\Pi^n\times(\Pi^m)^k$ and
$P_{y,X}=\{w\in\Sigma^k:W_X(w)\in B_y\}$ for $(y,X)\in I$.
For each $w\in\Sigma^k$ and each fixed $X$, the word $W_X(w)$ belongs to at least
$(\rho-\delta)|\Pi|^n$ of the sets $B_y$. Since $\rho\le1$, we have
$\delta\le\varepsilon$, proving the first assertion.

\leanverifiedat{DensityHalesJewett/RandomBlocks.lean}{129}{estimate with one block free}
Fix $L\in\mathcal L_\Sigma(k)$, interpret it also as a variable word
over $\Pi$, and choose $i$ with $L_i=\lambda$.
Fix $y$ and the blocks $x_j$ for $j\ne i$.
For $x\in\Pi^m$, write $X(x)$ for the tuple completed by $x_i=x$. Put
\[
 (\forall a\in\Pi)\quad D_a=\{x\in\Pi^m:W_{X(x)}(L(a))\in B_y\},
 \qquad M=\bigcap_{a\in\Sigma}D_a.
\]
As $W_{X(x)}(L(a))$ depends on $x$ only through $\varphi_a(x)$, each
$D_a$, $a\in\Sigma$, is $a$-insensitive. The set $D_\alpha$ is line-free, since
$\varphi_\alpha(x)=x$ and $W_{X(x)}(L(\alpha))$ is obtained from $x$ by
prepending and appending fixed words.
For $x\in M$, $W_{X(x)}(L(\alpha))$ is the missing point of the line
with points $W_{X(x)}(L(a))$, $a\in\Pi$, with respect to the line-free
set $B_y$. Hence $D_\alpha\cap M=\varnothing$.
Lemma~\ref{lem:missing} now gives
\[
 |D_\alpha|+\rho|M|\le(\rho+2\delta)|\Pi|^m.
\]
\leanverifiedat{DensityHalesJewett/RandomBlocks.lean}{191}{number of sets containing a fixed line}
Sum this inequality over $y$ and all choices of the blocks other
than $x_i$. The sum of the $|D_\alpha|$ counts the pairs $(y,X)\in I$
with $W_X(L(\alpha))\in B_y$; there are at least $(\rho-\delta)|I|$
such pairs by the choice of the $B_y$. The sum of the $|M|$ counts
the pairs with $L[\Sigma]\subseteq P_{y,X}$. Hence
\[
 (\rho-\delta)|I|+\rho|\{(y,X)\in I:L[\Sigma]\subseteq P_{y,X}\}|
 \le(\rho+2\delta)|I|.
\]
Thus $|\{(y,X)\in I:L[\Sigma]\subseteq P_{y,X}\}|\le3\delta|I|/\rho
=\varepsilon|I|$, proving the second assertion.
\end{proof}

\section{Proof of Theorem~\ref{thm:dhj}}

It suffices to show by induction on $|\Sigma|$ that $\delta_\Sigma(n)\to0$.
For $|\Sigma|=1$ we have $\delta_\Sigma(n)=0$ for every $n\ge1$.
Let $\Pi=\Sigma\cup\{\alpha\}$ with $\alpha\notin\Sigma$ and
$\Sigma\ne\varnothing$, and assume $\delta_\Sigma(n)\to0$.
Suppose $\rho=\inf_{n\ge1}\delta_\Pi(n)>0$. For any $k\ge1$ and
$\varepsilon>0$, apply Lemma~\ref{lem:substitution}, obtaining $(P_i)_{i\in I}$.
Counting the pairs $(i,w)$ with $w\in P_i$ and using~\eqref{eq:lines} gives
\[
 \rho-\varepsilon\le\frac{1}{|I|}\sum_{i\in I}\dens(P_i)
 \le \delta_\Sigma(k)+\varepsilon
 \frac{|\mathcal L_\Sigma(k)|}{|\Sigma|^k}.
\]
\leanverifiedat{DensityHalesJewett/Main.lean}{95}{direct extremal comparison}
Since $\varepsilon$ can be arbitrarily small, $\rho\le \delta_\Sigma(k)$ for
every $k\ge1$. This contradicts $\delta_\Sigma(k)\to0$ and completes the
induction. \qed

\section{Concluding remarks}

Hales and Jewett proved the colouring version in~\cite{HJ}. For
ergodic-theoretic proofs of the density version, see~\cite{FK3,FK,Austin}. The combinatorial
proof of Polymath~\cite{Polymath} uses density increments. The proof in~\cite{DKT} by Dodos, Kanellopoulos and Tyros uses the uniform measure
and a consequence of the Graham--Rothschild theorem; see also
Dodos and Kanellopoulos~\cite[Chapter~8]{DK}.
See~\cite{DT} for a probabilistic approach and~\cite{BKLM} for improved
bounds for three letters.

Observation~\ref{obs:uniform} is an extremal form of the nearly uniform
section estimates in~\cite[Lemma~4]{DKT} and~\cite[Lemma~8.5]{DK}.
Our $a$-insensitivity is the usual $(\alpha,a)$-insensitivity, used in
Shelah's original proof of the Hales--Jewett
theorem~\cite[Lemma~1.4]{Shelah}; see also~\cite[Definition~2.2]{DK}.
The decomposition of insensitive sets into subspaces is used
in~\cite[Lemmas~8.1 and~8.2]{Polymath},
\cite[Lemma~12 and Corollary~13]{DKT},
\cite[Lemma~8.13 and Corollary~8.14]{DK} and~\cite[Lemma~4]{DT}.
Our proof of Lemma~\ref{lem:tiling} packs subspaces separately in each
section rather than selecting a common subspace as
in~\cite[Lemma~12]{DKT} and~\cite[Lemma~8.13]{DK}.

The substitution in Section~4 is motivated by the block construction in
Shelah's original proof~\cite[Lemma~1.4]{Shelah} and by~\cite[Lemmas~3 and~7]{HKS}.
The study of lines with one missing point is analogous to the
colour-focusing method (see~\cite[Section~2.1]{GRS}); in
Lemma~\ref{lem:missing}, the role of the focus is played by the
missing $\alpha$-point. Lemma~\ref{lem:missing} is an extremal reformulation
of the density-increment argument of Polymath~\cite[Lemmas~7.2--7.4 and~8.2]{Polymath}
and Dodos, Kanellopoulos and Tyros~\cite[Lemma~10 and Corollaries~11 and~13]{DKT}.
In Lemma~\ref{lem:substitution} we instead use the estimate to bound the
frequency with which a fixed line, after substitution, has a missing point
in a suffix section.

\smallskip
\noindent\textit{Finite-block bound.}
Motivated by the question of Dodos and Tyros~\cite[Section~4.2]{DT}
about quantitative bounds for their Lemma~4, we record the thresholds
for tilings. With the notation of Section~3 and $0<\varepsilon<1$, let $m$
be the least positive integer with $\eta=\delta_{\Sigma,k}(m)\le\varepsilon/2$ and put
$\theta=(|\Sigma|/|\Pi|)^m$.
With $\ell$ blocks of length $m$ the proof of Lemma~\ref{lem:tiling}
gives error at most $\eta+(1-\theta)^\ell$ for every $n\ge \ell m$.
\leanverifiedat{DensityHalesJewett/BlockBounds.lean}{39}{finite block packing estimate}
Since $(1-\theta)^\ell\le\exp(-\theta \ell)$, a sufficient threshold for
Lemma~\ref{lem:tiling} is
\[
  T(k,\varepsilon)=m\bigl\lceil \theta^{-1}\log(2/\varepsilon)\bigr\rceil .
\]

For $\ell=|J|$, the proof of Lemma~\ref{lem:partition} gives the threshold
$n_\ell$, where $n_0=k$ and $n_{j+1}=T(n_j,\varepsilon/(2\ell))$ for
$0\le j<\ell$, since each refinement loses at most $\varepsilon/\ell$.
For a tiling of $\bigcap_{a\in J}D_a$ alone, we can instead use
$n_{j+1}=T(n_j,\varepsilon/\ell)$, as no complement tilings are needed.

\smallskip
\noindent\textit{Acknowledgements.}
We would like to thank Jaroslav Ne\v{s}et\v{r}il for useful discussions.

\smallskip
\noindent\textit{AI statement.}
The basic idea of the proof was isolated during discussions of
our work on equipartitions~\cite{HKS}.
ChatGPT Sol 6.2 was used as a proof-writing assistant.
It was also used to produce the Lean formalization.
The presentation was subsequently improved through interactive use of
ChatGPT Sol 6.2, ChatGPT Astra 6.3 and Gemini Carbon.
We take full responsibility for the paper and are proud of it.

\smallskip
\noindent\textit{Formalization.}
The proof has been formalized in Lean as a reusable library, available at
\url{\leanrepo} (\href{\leanrepo/tree/\leancommit}{version accompanying this article}).
\ifshowvalidation
The green Lean\,\ensuremath{\checkmark} marks link to the corresponding
machine-checked statements and proof steps.
\fi

\bibliographystyle{alpha}
\bibliography{references}

@article{Austin,
  author = {Tim Austin},
  title = {Deducing the density {Hales--Jewett} theorem from an infinitary removal lemma},
  journal = {Journal of Theoretical Probability},
  volume = {24},
  year = {2011},
  pages = {615--633}
}

@misc{BKLM,
  author = {Amey Bhangale and Subhash Khot and Yang P. Liu and Dor Minzer},
  title = {Reasonable bounds for combinatorial lines of length three},
  year = {2024},
  howpublished = {\href{https://arxiv.org/abs/2411.15137}{arXiv:2411.15137}}
}

@book{DK,
  author = {Pandelis Dodos and Vassilis Kanellopoulos},
  title = {Ramsey Theory for Product Spaces},
  series = {Mathematical Surveys and Monographs},
  volume = {212},
  publisher = {American Mathematical Society},
  address = {Providence, RI},
  year = {2016}
}

@article{DKT,
  author = {Pandelis Dodos and Vassilis Kanellopoulos and Konstantinos Tyros},
  title = {A simple proof of the density {Hales--Jewett} theorem},
  journal = {International Mathematics Research Notices},
  volume = {2014},
  pages = {3340--3352},
  year = {2014}
}

@article{DT,
  author = {Pandelis Dodos and Konstantinos Tyros},
  title = {A structure theorem for stochastic processes indexed by the discrete hypercube},
  journal = {Forum of Mathematics, Sigma},
  volume = {9},
  pages = {e8},
  year = {2021}
}

@article{FK3,
  author = {Hillel Furstenberg and Yitzhak Katznelson},
  title = {A density version of the {Hales--Jewett} theorem for {$k=3$}},
  journal = {Discrete Mathematics},
  volume = {75},
  pages = {227--241},
  year = {1989}
}

@article{FK,
  author = {Hillel Furstenberg and Yitzhak Katznelson},
  title = {A density version of the {Hales--Jewett} theorem},
  journal = {Journal d'Analyse Math\'ematique},
  volume = {57},
  pages = {64--119},
  year = {1991}
}

@book{GRS,
  author = {Ronald L. Graham and Bruce L. Rothschild and Joel H. Spencer},
  title = {Ramsey Theory},
  edition = {2nd},
  publisher = {John Wiley \& Sons},
  address = {New York},
  year = {1990}
}

@article{HJ,
  author = {Alfred W. Hales and Robert I. Jewett},
  title = {Regularity and positional games},
  journal = {Transactions of the American Mathematical Society},
  volume = {106},
  pages = {222--229},
  year = {1963}
}

@misc{HKS,
  author = {Jan Hubi{\v{c}}ka and Mat{\v{e}}j Kone{\v{c}}n{\'y} and Miodrag Soki{\'c} and Stevo Todor{\v{c}}evi{\'c}},
  title = {The homogeneous dual {Ramsey} theorem via {Hales--Jewett} with prescribed variable density},
  year = {2026},
  howpublished = {\href{https://arxiv.org/abs/2612.30251}{arXiv:2612.30251}}
}

@article{Polymath,
  author = {D. H. J. Polymath},
  title = {A new proof of the density {Hales--Jewett} theorem},
  journal = {Annals of Mathematics},
  volume = {175},
  pages = {1283--1327},
  year = {2012}
}

@article{Shelah,
  author = {Saharon Shelah},
  title = {Primitive recursive bounds for van der {Waerden} numbers},
  journal = {Journal of the American Mathematical Society},
  volume = {1},
  pages = {683--697},
  year = {1988}
}
\end{document}